\documentclass[11pt]{article}
\usepackage{graphicx}
\usepackage[T1]{fontenc}
\usepackage[utf8]{inputenc}
\usepackage[english]{babel}
\usepackage{amsmath,amssymb,amsthm,amscd}
\usepackage{amsfonts}
\usepackage{float}
\usepackage{array}
\usepackage[a4paper,left=1.5cm,right=1.5cm,top=2cm,bottom=2cm]{geometry}

\theoremstyle{plain}
\newtheorem{lemma}{Lemma}
\newtheorem{theorem}{Theorem}
\theoremstyle{remark}

\title{On the number of edges of the convex hull of a planar random walk without the general position assumption}
\author{A.\,O.~Mysliuk\thanks{Mysliuk Aleksandr --- Postgraduate, Lomonosov Moscow State University, Faculty of Mechanics and Mathematics, Chair of Probability Theory, e-mail: \texttt{aleksander.mysluk@gmail.com}}}
\date{}

\begin{document}
\selectlanguage{english}
\renewcommand{\proofname}{\textbf{Proof}}
\maketitle

\begin{abstract}
We generalize Baxter's cyclic permutation lemma to arbitrary planar vectors with nonzero sum. Using this generalization, we obtain an exact formula for the expected number of edges of the convex hull of a planar random walk in terms of probabilities associated with its partial sums. The formula requires only that the increments be independent and identically distributed. For the simple symmetric random walk on $\mathbb{Z}^2$, we prove the asymptotic formula
\[
    \mathbb{E}V_n=2\ln n+c_0+O\left(\frac{\ln n}{\sqrt n}\right),\qquad n\to\infty,
\]
where $V_n$ is the number of edges of the convex hull of the first $n+1$ partial sums and $c_0$ is given by a convergent series. The leading asymptotic term is the same as in the general position case.
\end{abstract}

\section{Introduction and statement of the problem.}

The asymptotic properties of convex hulls of random point sets have been studied since the 1960s. Classical results for random point sets were obtained by
A.~R\'enyi and R.~Sulanke~\cite{4,5} and B.~Efron~\cite{8}, and results for random walks by
G.~Baxter~\cite{1}, O.~Barndorff-Nielsen and G.~Baxter~\cite{2}, F.~Spitzer and H.~Widom~\cite{6},
V.~Vysotsky and D.~Zaporozhets~\cite{3}, among many others. The results of F.~Spitzer~\cite{7} and
E.~Sparre Andersen~\cite{11,12} are important for the study of combinatorial and geometric properties of convex hulls of random walks.

Although a random walk on the lattice $\mathbb{Z}^d$ is a special case of a random walk in
$\mathbb{R}^d$, results for $\mathbb{R}^d$ do not always apply directly to $\mathbb{Z}^d$,
since the assumptions on the increments may fail on a lattice. One common assumption is general position, which generally fails for lattice random walks. Some
results extend to lattices. For example, in~\cite{3,9,10}, the assumptions on the random walks allow for the lattice case. Recent work on absorption probabilities under general position includes~\cite{16}. In~\cite{17,18}, formulas for expected mixed volumes and absorption probabilities were obtained without the general position assumption. However, many results on combinatorial and geometric properties of convex hulls require general position. One such property is the number of faces of the convex hull of a random walk.

Let $V_n$ denote the number of edges of the convex hull of the first $n+1$ partial sums of a random
walk, including the starting point. In~\cite{1}, the following exact formula for the expected number
of edges of the convex hull of a planar random walk with independent and identically distributed
increments in general position was obtained:
\[
    \mathbb{E}V_n=2\sum_{k=1}^{n}\frac{1}{k}.
\]
In particular, its leading asymptotic term is $2\ln n$ as $n\to\infty$.
Generalizations of this result to random walks in $\mathbb{R}^d$ were obtained in~\cite{2,3,15}. The formulas for the expected number of faces rely on general position.

In this paper, we obtain three main results.

First, we generalize the cyclic permutation lemma (Lemma~\ref{lem:lattice_cyclic}) to arbitrary two-dimensional vectors with nonzero sum.

Second, we obtain an exact formula for the expected number of edges of the convex hull of a planar random walk (Theorem~\ref{thm:expected_vertices}):
\[
    \mathbb{E}V_n=2\sum_{k=1}^{n}\mu_k,
\]
where $\mu_k$ is the probability that $S_k\neq 0$ and all intermediate partial sums lie strictly to the left of the oriented line through the origin in the direction of $S_k$, except for possible returns to the origin. The formula requires only that the increments be independent and identically distributed. No further assumptions on their distribution are needed. If the convex hull is a line segment, we count it as having two edges. If it consists of a single point, we set $V_n=0$.

Third, for the simple symmetric random walk on the two-dimensional lattice $\mathbb{Z}^2$, we prove the asymptotic formula (Theorem~\ref{thm:vertices_asymptotics}):
\[
    \mathbb{E}V_n=2\ln n+c_0+O\left(\frac{\ln n}{\sqrt n}\right),\qquad n\to\infty,
\]
where the constant $c_0$ is given by a convergent series. Thus, even without general position, the leading asymptotic term is the same as in Baxter's classical formula.

\section{Generalization of the cyclic permutation lemma without the general position assumption}

We need a version of the cyclic permutation lemma that does not require general position of the increments. We first state the original lemma, following \cite{1}. Let $Z_1,\dots,Z_n$ be
two-dimensional vectors, and let $S_0,\dots,S_n$ be the partial sums of the vectors
$Z_i$, with $S_0=0$. Denote by $S_i(\sigma)$ the partial sums after applying the permutation
$\sigma$ to the vectors $Z_1,\dots,Z_n$. Let $A$ be a nonempty subset of the set of indices
$\{1,\dots,n\}$, and denote by $Z_A=\sum_{i\in A}Z_i$ the sum of the vectors with indices in $A$.
The cyclic permutation lemma states the following.

\begin{lemma}[Cyclic permutation lemma]\label{lem:classical_cyclic}
Let $n\geq 2$, and suppose that the vectors $Z_1,\dots,Z_n$ are such that if $Z_A$ is collinear with
$Z_B$ for some nonempty subsets $A,B$, then $A=B$. Then there exists a unique cyclic permutation
$\sigma$ of the vectors $Z_1,\dots,Z_n$ such that all intermediate partial sums $S_i(\sigma)$,
$i=1,\dots,n-1$, lie strictly to the left of the oriented line passing through the points
$S_0(\sigma)=S_0=0$ and $S_n(\sigma)=S_n$. The same statement holds for the right half-plane.
\end{lemma}

If the increments do not satisfy the general position condition of Lemma~\ref{lem:classical_cyclic}, the lemma does not apply directly. We replace the requirement that all
intermediate partial sums lie strictly to the left of the line through the starting and ending
points with the following condition: all intermediate partial sums $S_i(\sigma)$ lie in the closed
left half-plane determined by this line, and contacts with the line are allowed only at the starting
point $S_0(\sigma)=0$. For vectors $a=(a_1,a_2)$ and $b=(b_1,b_2)$, set
\[
    [a,b]=a_1b_2-a_2b_1.
\]

In other words, when $S_n\neq 0$, we require the condition
\begin{equation}
    \begin{cases}
        [S_n,S_i(\sigma)]\geq 0,\\\relax
        [S_n,S_i(\sigma)]=0\ \Rightarrow\ S_i(\sigma)=0,
    \end{cases}
    \qquad i=1,\dots,n-1,
    \label{eq:lattice_cyclic_condition}
\end{equation}
For the right half-plane, the corresponding condition is
\begin{equation}
    \begin{cases}
        [S_n,S_i(\sigma)]\leq 0,\\\relax
        [S_n,S_i(\sigma)]=0\ \Rightarrow\ S_i(\sigma)=0,
    \end{cases}
    \qquad i=1,\dots,n-1.
    \label{eq:lattice_cyclic_condition_right}
\end{equation}

In what follows, we consider a planar random walk whose increments $Z_1,Z_2,\dots$ are independent
and identically distributed random vectors. In this and the next section, we make no further assumptions on the distribution of the increments.

Denote by $\mu_k$ the probability that $S_k\neq 0$ and that the polygonal path $S_0,\dots,S_k$
satisfies condition \eqref{eq:lattice_cyclic_condition} for the identity permutation, that is,
\begin{equation}
    \mu_k=\mathbb{P}\left(
    \begin{array}{l}
        S_k\neq 0;\\\relax
        [S_k,S_i]\geq 0,\quad 1\leq i<k;\\\relax
        [S_k,S_i]=0\ \Rightarrow\ S_i=0,\quad 1\leq i<k
    \end{array}
    \right).
    \label{eq:mu_k}
\end{equation}
Denote by $\mu_k^-$ the probability of the analogous event for the right half-plane, that is, the
probability that condition \eqref{eq:lattice_cyclic_condition_right} holds for the identity
permutation when $S_k\neq 0$. Below we show that $\mu_k^-=\mu_k$ even when the increment
distribution is not symmetric.

We call a cyclic permutation $\sigma$ admissible if $S_n\neq 0$ and it satisfies condition
\eqref{eq:lattice_cyclic_condition}. We define admissibility for the right half-plane in the same way, using condition \eqref{eq:lattice_cyclic_condition_right}. We can now generalize the cyclic permutation lemma.

\begin{lemma}\label{lem:lattice_cyclic}
Let $Z_1,\dots,Z_n$ be arbitrary two-dimensional vectors such that $S_n\neq 0$. Then the number of
admissible cyclic permutations is either zero or one. If the vectors $Z_1,\dots,Z_n$ also satisfy the assumptions of Lemma~\ref{lem:classical_cyclic}, the number of admissible cyclic
permutations is one. The same statements hold for the right half-plane.
\end{lemma}

\begin{proof}
Extend the sequence of partial sums $S_j$ cyclically to all integer values of $j$ according to the
rule
\[
    S_{j+n}=S_j+S_n.
\]
In other words, the segments of the polygonal path repeat periodically: $Z_{j+n}=Z_j$. The extended path is shown in
Fig.~\ref{fig:cyclic_path}.

\begin{figure}[H]
    \centering
    \includegraphics[width=0.96\textwidth]{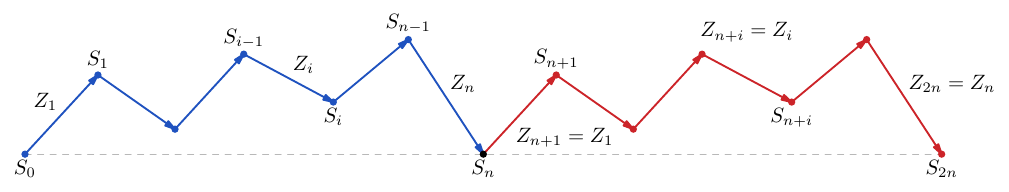}
    \caption{Cyclic extension of the polygonal path. The original path is shown in blue and its extension in red.}
    \label{fig:cyclic_path}
\end{figure}

Consider the sequence $Y_j=[S_n,S_j]$. The value $Y_j$ is the product of the length of
$S_n$ and the projection of $S_j$ onto the unit normal to $S_n$ pointing to its left.
Thus, $Y_j$ is the signed distance of $S_j$ from the line through the origin in the direction $S_n$, multiplied by $|S_n|$. Since
\[
    Y_{j+n}=[S_n,S_j+S_n]=[S_n,S_j]=Y_j
\]
the sequence has period $n$. Denote by $T$ the set of times when it reaches its minimum:
\[
    T=\left\{j\in\mathbb{Z}:Y_j=\min_{0\leq i<n}Y_i\right\}.
\]
Geometrically, the times in $T$ are the times when the path touches a supporting line parallel to $S_n$. The entire extended path lies in the closed left half-plane of this line, oriented in the direction $S_n$. Let $\sigma_t$ be the cyclic permutation
given by a shift of $t$ positions (starting with $Z_{t+1}$ for $0\leq t<n$). The partial sums after this permutation are
\[
    S_i(\sigma_t)=S_{t+i}-S_t,\qquad i=0,\dots,n.
\]
Thus, the permutation $\sigma_t$ satisfies condition \eqref{eq:lattice_cyclic_condition} if
and only if
\begin{equation}
    t\in T,\qquad S_j=S_t\quad\text{for all }j\in T\cap(t,t+n).
    \label{eq:admissible_shift}
\end{equation}
Suppose there are two distinct cyclic permutations $\sigma_t$ and $\sigma_{t'}$ satisfying
condition \eqref{eq:admissible_shift}, with $0\leq t<t'<n$. Since $t'\in T\cap(t,t+n)$, the
admissibility of $\sigma_t$ implies that $S_{t'}=S_t$. By the periodicity of $Y_j$, we have $t+n\in T\cap(t',t'+n)$. Hence the admissibility of $\sigma_{t'}$ implies
that $S_{t+n}=S_{t'}$. Thus,
\[
    S_t+S_n=S_{t+n}=S_{t'}=S_t,
\]
which gives $S_n=0$, contradicting the assumption of the lemma. The proof for the right half-plane is the same, with the minimum of $Y_j$ replaced by its maximum.

We now prove existence under the assumptions of Lemma~1. Indeed,
if for some $0\leq i<j<n$ we have $Y_i=Y_j$, then
\[
    [S_n,S_j-S_i]=0,
\]
that is, the vectors
\[
    S_n=\sum_{r=1}^n Z_r
    \quad \text{and} \quad
    S_j-S_i=\sum_{r=i+1}^j Z_r
\]
are collinear, contradicting the assumptions of Lemma~\ref{lem:classical_cyclic}.

Thus, the values $Y_0,\dots,Y_{n-1}$ are all distinct, so the minimum occurs at a unique index $t\in\{0,\dots,n-1\}$. By the periodicity of the sequence $Y_j$, we have
\[
    T\cap(t,t+n)=\varnothing.
\]
Thus, condition \eqref{eq:admissible_shift} holds, and
\[
    [S_n,S_i(\sigma_t)]>0,\qquad i=1,\dots,n-1.
\]
Hence, under the assumptions of Lemma~1, there is exactly one admissible cyclic permutation. For the right half-plane, replace the minimum by the maximum.
\end{proof}

We now show that for a random walk with independent and identically distributed increments the probabilities $\mu_k$ and $\mu_k^-$ are equal. Symmetry of the increment distribution is not
required.

Consider a fixed sequence of increments $Z_1,\dots,Z_k$ and the same increments in reverse order, $Z_k,\dots,Z_1$. We show that if the first sequence has an admissible cyclic permutation, then the reversed sequence has one for the right half-plane.

Indeed, let $\sigma_t$ be an admissible permutation of the first sequence. Set $w=S_k$ and extend
the polygonal path cyclically as in the proof of Lemma~\ref{lem:lattice_cyclic}. All contact times with the supporting line in the period $[t,t+k)$ belong to the set $T$, and by condition
\eqref{eq:admissible_shift} the corresponding points are equal to $S_t$. Let $u$ be the last of these times:
\[
    u=\max\bigl(T\cap[t,t+k)\bigr).
\]
Then $S_u=S_t$. If a new period starts at time $u$, all intermediate contacts are in the next period and occur at $S_u+w$. Indeed, there are
no contacts in the interval $(u,t+k)$ by the choice of $u$, and the contacts in
$[t+k,u+k)$ are translations of the contacts in $[t,u)$ by $w$.

Now reverse the order of the increments on the segment from $u$ to $u+k$. The partial sums of the reversed path are
\[
    \widehat S_i=S_{u+k}-S_{u+k-i},\qquad i=0,\dots,k.
\]
Since $[w,S_{u+k}]=[w,S_u]$ and $u\in T$, we have
\[
    [w,\widehat S_i]=[w,S_u]-[w,S_{u+k-i}]\leq 0.
\]
If equality holds for some $0<i<k$, then the time $u+k-i$ is an intermediate contact time on the
segment $[u,u+k]$. By the argument above, $S_{u+k-i}=S_u+w=S_{u+k}$, so $\widehat S_i=0$.
Thus, the resulting permutation satisfies condition
\eqref{eq:lattice_cyclic_condition_right}. It is a cyclic permutation of $Z_k,\dots,Z_1$.

The converse follows in the same way: swap the left and right half-planes and reverse the increments again.

Thus, by Lemma~\ref{lem:lattice_cyclic}, the number of admissible permutations of the original
sequence for the left half-plane equals the number of admissible permutations of the reversed
sequence for the right half-plane (both numbers are zero or one). When $S_k=0$, both numbers are
zero by definition.

On the other hand, since the increments are independent and identically distributed, the distribution of $Z_1,\dots,Z_k$ is the same as that of the sequence $Z_k,\dots,Z_1$,
and the probability that each of the $k$ cyclic permutations is admissible is $\mu_k$ for the left
half-plane and $\mu_k^-$ for the right half-plane. Comparing the two expected numbers of admissible permutations gives $k\mu_k=k\mu_k^-$, that is,
\begin{equation}
    \mu_k=\mu_k^-.
    \label{eq:mu_left_right}
\end{equation}

\section{Expected number of edges of the convex hull}

As in the previous section, let $Z_1,Z_2,\dots$ be independent and identically distributed
two-dimensional random vectors, and let $S_0,\dots,S_n$ be the corresponding partial sums. Denote by
$C_n$ the convex hull of the points $S_0,\dots,S_n$, and by $V_n$ the number of edges of this convex
hull. If the convex hull is a line segment, we count it as having two edges (one for each of the two
half-planes). If the convex hull consists of a single point, set $V_n=0$.

We now express the expected number of edges in terms of the probabilities $\mu_k$ from the previous section.

\begin{theorem}
\label{thm:expected_vertices}
For a planar random walk with independent and identically distributed increments and every $n\geq 1$, we have
\begin{equation}
    \mathbb{E}V_n=2\sum_{k=1}^{n}\mu_k,
    \label{eq:expected_vertices}
\end{equation}
where $\mu_k$ are defined by equation \eqref{eq:mu_k}.
\end{theorem}

To prove Theorem~\ref{thm:expected_vertices}, we need the following lemma for a one-dimensional
random walk.

\begin{lemma}
\label{lem:sparre_andersen}
Let $\xi_1,\xi_2,\dots$ be independent and identically distributed random variables, and let
$Y_0,Y_1,\dots$ be the corresponding partial sums, with $Y_0=0$. Set
\[
    p_k=\mathbb{P}(Y_1<0,\dots,Y_k<0),\qquad q_k=\mathbb{P}(Y_1\geq 0,\dots,Y_k\geq 0),
\]
and set $p_0=q_0=1$. Then for any nonnegative integer $N$ we have
\begin{equation}
    \sum_{k=0}^{N}p_kq_{N-k}=1.
    \label{eq:sparre_andersen}
\end{equation}
\end{lemma}

Equation \eqref{eq:sparre_andersen} follows directly from Sparre Andersen's formulas for the
generating functions (see~\cite{12}):

\[
    \sum_{k=0}^{\infty}p_ks^k = \exp\left( \sum_{k=1}^{\infty} \frac{s^k}{k}\mathbb{P}(Y_k<0) \right),\qquad \sum_{k=0}^{\infty}q_ks^k = \exp\left( \sum_{k=1}^{\infty} \frac{s^k}{k}\mathbb{P}(Y_k\geq 0) \right).
\]
Since the events $\{Y_k<0\}$ and $\{Y_k\geq 0\}$ are complementary, we have
\[
    \mathbb{P}(Y_k<0)+\mathbb{P}(Y_k\geq 0)=1.
\]
Thus, for $|s|<1$
\[
    \left(\sum_{k=0}^{\infty}p_ks^k\right)
    \left(\sum_{k=0}^{\infty}q_ks^k\right)
    =\frac{1}{1-s}.
\]
Comparing coefficients of $s$, we obtain \eqref{eq:sparre_andersen}. In
particular, if the increment distribution is symmetric, the strict negative inequalities in the
definition of $p_k$ can be replaced by strict positive inequalities.

We now prove Theorem~\ref{thm:expected_vertices}.

\begin{proof}[Proof of Theorem~\ref{thm:expected_vertices}]
Consider an edge of the convex hull $C_n$ and the line $l$ that contains it. Since $l$ is a
supporting line of the convex hull, all partial sums $S_0,\dots,S_n$ lie in one of the closed
half-planes determined by the line $l$.

Let $n_1$ be the first time the random walk reaches the line $l$, that is,
\[
    n_1=\min\{j:\ S_j\in l\}.
\]
Denote by $n_2$ the first time the random walk reaches the line $l$ at a point different from $S_{n_1}$, that is,
\[
    n_2=\min\{j>n_1:\ S_j\in l,\ S_j\neq S_{n_1}\}.
\]
This time exists because the line $l$ contains at least two distinct points of the random walk.

Note that the points $S_{n_1}$ and $S_{n_2}$ need not be vertices of the convex hull. However, for
each edge of the convex hull, this procedure determines a unique pair of times $n_1,n_2$.

Set
\[
    w=S_{n_2}-S_{n_1}.
\]
First suppose that all partial sums lie in the closed left half-plane of the line
through the points $S_{n_1}$ and $S_{n_2}$, oriented in the direction of $w$.

The times $n_1,n_2$ are selected by this procedure if and only if the following conditions hold:

\begin{equation}
    [w,S_j-S_{n_1}]>0,\qquad 0\leq j<n_1.
    \label{eq:edge_first_part}
\end{equation}

\begin{equation}
    \begin{cases}
        [w,S_j-S_{n_1}]\geq 0,\\\relax
        [w,S_j-S_{n_1}]=0
        \ \Rightarrow\ S_j=S_{n_1},
    \end{cases}
    \quad n_1<j<n_2.
    \label{eq:edge_middle_part}
\end{equation}

\begin{equation}
    [w,S_j-S_{n_1}]\geq 0,\qquad n_2<j\leq n.
    \label{eq:edge_last_part}
\end{equation}
We also require $w\neq 0$.

Condition \eqref{eq:edge_first_part} means that before time $n_1$ the random walk never reaches the supporting line.

Condition \eqref{eq:edge_middle_part} means that between times $n_1$ and $n_2$ the random walk may
reach this line, but only at the point $S_{n_1}$.

Finally, condition \eqref{eq:edge_last_part} means that after time $n_2$ the random walk does not
leave the same closed half-plane. There are no further restrictions on where the walk touches the supporting line.

Denote by $A_{n_1,n_2}^{+}$ the event that $w\neq 0$ and conditions
\eqref{eq:edge_first_part}--\eqref{eq:edge_last_part} hold. Similarly, define the event
$A_{n_1,n_2}^{-}$ for the case where the random walk lies to the right of the line.

For each edge of a nondegenerate convex hull, this procedure determines a unique pair of times $n_1,n_2$ and a corresponding half-plane. Thus,
\begin{equation}
    V_n=
    \sum_{0\leq n_1<n_2\leq n}
    \left(
        \mathbf{1}_{A_{n_1,n_2}^{+}}+
        \mathbf{1}_{A_{n_1,n_2}^{-}}
    \right),
    \label{eq:vertices_indicators}
\end{equation}
where $\mathbf{1}_A$ denotes the indicator of the event $A$.

If the convex hull is a line segment, there is a unique pair of times $n_1,n_2$ for which both
events $A_{n_1,n_2}^{+}$ and $A_{n_1,n_2}^{-}$ occur. In this case the right-hand side of \eqref{eq:vertices_indicators} is two, so the equality also holds for a line segment. If the convex hull consists of a single point, all increments are zero and
neither of the events $A_{n_1,n_2}^{+}$ and $A_{n_1,n_2}^{-}$ occurs. Hence equation
\eqref{eq:vertices_indicators} also holds in this case.

Taking expectations in \eqref{eq:vertices_indicators}, we obtain
\begin{equation}
    \mathbb{E}V_n=
    \sum_{0\leq n_1<n_2\leq n}
    \left(
        \mathbb{P}(A_{n_1,n_2}^{+})+
        \mathbb{P}(A_{n_1,n_2}^{-})
    \right).
    \label{eq:expected_vertices_prob}
\end{equation}
Without reflection symmetry of the increment distribution, the probabilities of
the events $A_{n_1,n_2}^{+}$ and $A_{n_1,n_2}^{-}$ for fixed $n_1,n_2$ need not be equal.
We therefore compute the two sums of probabilities separately.

We now compute the probability of the event $A_{n_1,n_2}^{+}$. To do so, fix the increments
\[
    Z_{n_1+1},\dots,Z_{n_2}.
\]
This also fixes the vector
\[
    w=S_{n_2}-S_{n_1}
     =\sum_{j=n_1+1}^{n_2}Z_j.
\]

For any nonzero vector $w$, consider the one-dimensional random walk with partial sums
\[
    Y_j^{(w)}=[w,S_j].
\]
Set
\[
    p_m(w)=\mathbb{P} \left(Y_1^{(w)}>0,\dots,Y_m^{(w)}>0\right),\qquad q_m(w)=\mathbb{P} \left(Y_1^{(w)}\geq 0,\dots,Y_m^{(w)}\geq 0\right),
\]
and set $p_0(w)=q_0(w)=1$.

Since the increments of the original random walk are independent and identically distributed, so are the increments of the one-dimensional random walk. Note that
$p_m(-w)$ is the probability that all its first $m$ partial sums are strictly negative.

Consider the first part of the random walk $S_0,\dots,S_{n_1}$. Condition \eqref{eq:edge_first_part}
can be written as
\[
    [w,S_{n_1-j}-S_{n_1}]>0,
    \qquad j=1,\dots,n_1.
\]
The differences $S_{n_1-j}-S_{n_1}$ for $j=1,\dots,n_1$ are the partial sums of the increments
$-Z_{n_1},\dots,-Z_1$. For fixed increments of the middle part, the probability of this condition is
$p_{n_1}(-w)$, since the increments are independent and identically distributed. Symmetry of the
increment distribution is not required here.

Similarly, consider the last part of the random walk $S_{n_2},\dots,S_n$. Since
\[
    [w,S_{n_2}-S_{n_1}]=[w,w]=0,
\]
we have
\[
    [w,S_j-S_{n_1}]
    =
    [w,S_j-S_{n_2}].
\]
Thus, for fixed $w$, the probability of condition \eqref{eq:edge_last_part} is $q_{n-n_2}(w)$.

Denote by $B_{n_1,n_2}$ the event that $w\neq 0$ and condition \eqref{eq:edge_middle_part} holds.

Once the increments of the middle part of the random walk are fixed, we know whether the event $B_{n_1,n_2}$ occurs. The conditions \eqref{eq:edge_first_part} and
\eqref{eq:edge_last_part} depend on two disjoint groups of increments, both independent of the middle part.

Thus, by independence of the increments and the law of total probability, we obtain
\begin{equation}
    \mathbb{P}(A_{n_1,n_2}^{+})
    =
    \mathbb{E}\left[
        \mathbf{1}_{B_{n_1,n_2}}
        p_{n_1}(-w)q_{n-n_2}(w)
    \right].
    \label{eq:edge_probability}
\end{equation}
When $w=0$, we set the expression inside the expectation to zero.

Set $k=n_2-n_1$. Translate the middle part of the random walk so that it starts at the origin:
\[
    \widetilde S_j=S_{n_1+j}-S_{n_1},
    \qquad j=0,\dots,k.
\]
The distribution of the partial sums $\widetilde S_0,\dots,\widetilde S_k$ is the same as that of the partial sums $S_0,\dots,S_k$.

Also,
\[
    \widetilde S_k=w,
\]
and condition \eqref{eq:edge_middle_part} takes the form
\[
    \begin{cases}
        [\widetilde S_k,\widetilde S_j]\geq 0,\\\relax
        [\widetilde S_k,\widetilde S_j]=0
        \ \Rightarrow\ \widetilde S_j=0,
    \end{cases}
    \quad j=1,\dots,k-1.
\]
Thus, this is exactly condition \eqref{eq:lattice_cyclic_condition}
from the previous section.

Denote by $B_k$ the event that $S_k\neq 0$ and the polygonal path $S_0,\dots,S_k$ satisfies
condition \eqref{eq:lattice_cyclic_condition}. By the definition of $\mu_k$
we have
\[
    \mathbb{P}(B_k)=\mu_k.
\]
Thus, equation \eqref{eq:edge_probability} can be written as
\[
    \mathbb{P}(A_{n_1,n_2}^{+})
    =
    \mathbb{E}\left[
        \mathbf{1}_{B_k}
        p_{n_1}(-S_k)q_{n-n_1-k}(S_k)
    \right].
\]

Changing the summation indices from $n_1,n_2$ to $n_1,k$, we obtain
\[
    \sum_{0\leq n_1<n_2\leq n}\mathbb{P}(A_{n_1,n_2}^{+}) = \sum_{k=1}^{n} \sum_{n_1=0}^{n-k} \mathbb{E}\left[ \mathbf{1}_{B_k} p_{n_1}(-S_k)q_{n-n_1-k}(S_k) \right] = \sum_{k=1}^{n} \mathbb{E}\left[ \mathbf{1}_{B_k} \sum_{n_1=0}^{n-k} p_{n_1}(-S_k)q_{n-k-n_1}(S_k) \right].
\]

By Lemma~\ref{lem:sparre_andersen}, for any fixed nonzero vector $w$ we have
\[
    \sum_{n_1=0}^{n-k}
    p_{n_1}(-w)q_{n-k-n_1}(w)=1.
\]
On the event $B_k$ we therefore have
\[
    \sum_{n_1=0}^{n-k}
    p_{n_1}(-S_k)q_{n-k-n_1}(S_k)=1.
\]
Thus,
\begin{equation}
    \sum_{0\leq n_1<n_2\leq n}\mathbb{P}(A_{n_1,n_2}^{+})
    =\sum_{k=1}^{n}\mathbb{P}(B_k)
    =\sum_{k=1}^{n}\mu_k.
    \label{eq:expected_left_edges}
\end{equation}

Now consider the events $A_{n_1,n_2}^{-}$. The same argument applies with $w$ replaced by $-w$ in the half-plane conditions. In this case the probabilities for the first and last parts are
$p_{n_1}(w)$ and $q_{n-n_2}(-w)$. By Lemma~\ref{lem:sparre_andersen}, their products also sum to one
over $n_1$:
\[
    \sum_{n_1=0}^{n-k}p_{n_1}(w)q_{n-k-n_1}(-w)=1.
\]
The event corresponding to $B_k$ for the right half-plane has probability $\mu_k^-$. Thus,
\[
    \sum_{0\leq n_1<n_2\leq n}\mathbb{P}(A_{n_1,n_2}^{-})
    =\sum_{k=1}^{n}\mu_k^-.
\]
Substituting these expressions into \eqref{eq:expected_vertices_prob} and using
\eqref{eq:mu_left_right} proved in the previous section, we finally obtain
\[
    \mathbb{E}V_n=\sum_{k=1}^{n}(\mu_k+\mu_k^-)
    =2\sum_{k=1}^{n}\mu_k,
\]
as required.
\end{proof}

Equation \eqref{eq:expected_vertices} reduces the study of the expected number of edges to the study of $\mu_k$ as
$k\to\infty$.

To study these probabilities, we use the generalized cyclic permutation lemma.

Let $\sigma_0,\dots,\sigma_{k-1}$ be all cyclic permutations of the increments $Z_1,\dots,Z_k$ of
the random walk. Denote by $\kappa_k$ the number of admissible cyclic permutations of these
increments. Recall that by Lemma~\ref{lem:lattice_cyclic} we have $\kappa_k\in\{0,1\}$. When
$S_k=0$, set $\kappa_k=0$.

Since the increments of the random walk are independent and identically distributed, the distribution of the partial sums after any cyclic permutation coincides with the
distribution of the original partial sums.

Thus, the probability that the cyclic permutation $\sigma_j$ is admissible equals $\mu_k$
for every $j=0,\dots,k-1$. Hence,
\[
    \mathbb{E}\kappa_k = \mathbb{E}\left( \sum_{j=0}^{k-1} \mathbf{1}_{\{\sigma_j\text{ is admissible}\}} \right) = \sum_{j=0}^{k-1} \mathbb{P}(\sigma_j\text{ is admissible}) =k\mu_k.
\]
Hence we obtain
\begin{equation}
    \mu_k=\frac{\mathbb{E}\kappa_k}{k}.
    \label{eq:mu_kappa}
\end{equation}

On the other hand, by Lemma~\ref{lem:lattice_cyclic} the number of admissible cyclic permutations
is either zero or one. Therefore,
\[
    \mathbb{E}\kappa_k
    =
    \mathbb{P}(\kappa_k=1)
    =
    1-\mathbb{P}(\kappa_k=0).
\]
Set
\begin{equation}
    \delta_k=\mathbb{P}(\kappa_k=0).
    \label{eq:delta_k}
\end{equation}
In other words, $\delta_k$ is the probability that a random walk of length $k$ has no admissible cyclic permutation of its increments.

It follows from \eqref{eq:mu_kappa} that
\begin{equation}
    \mu_k=\frac{1-\delta_k}{k}.
    \label{eq:mu_delta}
\end{equation}

Thus, Theorem~\ref{thm:expected_vertices} gives the following formula for the expected number of edges:
\begin{equation}
    \mathbb{E}V_n
    =
    2\sum_{k=1}^{n}\frac{1-\delta_k}{k}
    =
    2\sum_{k=1}^{n}\frac1k
    -
    2\sum_{k=1}^{n}\frac{\delta_k}{k}.
    \label{eq:expected_vertices_delta}
\end{equation}

Note that when the increments of the random walk almost surely satisfy the assumptions of Lemma~1,
we have $\delta_k=0$ for all $k$, provided that $S_k\neq 0$ almost surely. In this case equation
\eqref{eq:expected_vertices_delta} yields Baxter's classical formula
\[
    \mathbb{E}V_n=2\sum_{k=1}^{n}\frac1k.
\]

In the lattice case the probabilities $\delta_k$ are generally nonzero. Thus, the difference
between the expected number of edges of the convex hull of a lattice random walk and the classical expectation is given by the sum
\[
    2\sum_{k=1}^{n}\frac{\delta_k}{k}.
\]
The asymptotic behavior of this sum for the simple symmetric random walk on the lattice
$\mathbb{Z}^2$ is studied in the next section.

\section{Asymptotics of the expected number of edges for a simple symmetric random walk}

So far, we have only assumed that the increments are independent and identically distributed. In this section we consider the simple symmetric random
walk on the lattice $\mathbb{Z}^2$, that is, we assume that
\[
    \mathbb{P}(Z_i=(1,0))=\mathbb{P}(Z_i=(-1,0))
    =\mathbb{P}(Z_i=(0,1))=\mathbb{P}(Z_i=(0,-1))=\frac14.
\]
By \eqref{eq:expected_vertices_delta} obtained in the previous section, for this random
walk we have
\[
    \mathbb{E}V_n=
    2\sum_{k=1}^{n}\frac{1-\delta_k}{k},
\]
where $\delta_k$ is the probability that there is no admissible permutation among all cyclic
permutations of the increments of a random walk of length $k$.

We now study the expected number of edges as $n\to\infty$.

\begin{theorem}
\label{thm:vertices_asymptotics}
For the simple symmetric random walk on the lattice $\mathbb{Z}^2$ we have the asymptotic formula
\begin{equation}
    \mathbb{E}V_n=
    2\ln n+c_0+
    O\left(\frac{\ln n}{\sqrt{n}}\right),
    \qquad n\to\infty,
    \label{eq:vertices_asymptotics}
\end{equation}
where
\begin{equation}
    c_0=2\gamma-
    2\sum_{k=1}^{\infty}\frac{\delta_k}{k},
    \label{eq:c0}
\end{equation}
and $\gamma$ is Euler's constant.
\end{theorem}

To prove this theorem, we need to estimate how fast the probabilities $\delta_k$ decay as $k\to\infty$. We first prove several lemmas.

A nonzero vector $d=(d_1,d_2)\in\mathbb{Z}^2$ is called primitive if
\[
    \gcd(|d_1|,|d_2|)=1.
\]
For any nonzero vector $w=(w_1,w_2)\in\mathbb{Z}^2$, set
\[
    d(w)=
    \frac{w}{\gcd(|w_1|,|w_2|)}.
\]
Thus, $d(w)$ is the primitive vector in the same direction as $w$.

\begin{lemma}\label{lem:walk_estimates}
There exist positive constants $C_1,c_1,C_2$ such that for every $m\geq 1$, $x\in\mathbb{Z}^2$ and
$R\geq 0$ we have the estimates
\begin{equation}
    \mathbb{P}(S_m=x)
    \leq \frac{C_1}{m}
    \exp\left(-c_1\frac{|x|^2}{m}\right),
    \label{eq:two_dimensional_gaussian}
\end{equation}
\begin{equation}
    \mathbb{P}(|S_m|>R)
    \leq
    4\exp\left(-\frac{R^2}{2m}\right),
    \label{eq:walk_tail}
\end{equation}
and for every primitive vector $d$ and every $v\in\mathbb{Z}^2$ we have the estimate
\begin{equation}
    \mathbb{P}(S_m\in v+\mathbb{Z}d)
    \leq C_2\left(
        \frac{1}{m}
        +
        \frac{1}{|d|\sqrt{m}}
    \right).
    \label{eq:line_probability}
\end{equation}
The constants $C_1,c_1,C_2$ do not depend on $m,x,R,d,v$.
\end{lemma}

\begin{proof}
Let
\[
    S_m=(S_m^{(1)},S_m^{(2)})
\]
be the partial sums of the simple symmetric random walk on the lattice $\mathbb{Z}^2$. Consider the
random variables
\[
    U_m=S_m^{(1)}+S_m^{(2)},
    \qquad
    W_m=S_m^{(1)}-S_m^{(2)}.
\]
Note that the sequences $U_m$ and $W_m$ are two independent simple symmetric random
walks on the lattice $\mathbb{Z}$. Indeed, the pairs of increments $(U_m-U_{m-1},W_m-W_{m-1})$ take the values
\[
    (1,1),\quad (1,-1),\quad (-1,1),\quad (-1,-1)
\]
each with probability $1/4$.

For a simple symmetric random walk in one dimension, there are constants $C_3,c_2>0$ such that
for every $a\in\mathbb{Z}$ we have the estimate
\begin{equation}
    \mathbb{P}(U_m=a)
    \leq \frac{C_3}{\sqrt{m}}
    \exp\left(-c_2\frac{a^2}{m}\right),
    \qquad m\geq 1.
    \label{eq:one_dimensional_gaussian}
\end{equation}

Indeed, if $m$ and $a$ have the same parity and $|a|\leq m$, then
\[
    \mathbb{P}(U_m=a)
    =
    \frac{1}{2^m}
    \binom{m}{(m+a)/2}.
\]
Otherwise, this probability is zero.

By Stirling's formula, this probability is at most $C_3/\sqrt{m}$.
Also, for $0\leq a\leq m-2$ with $a$ and $m$ of the same parity, we have
\[
    \frac{\mathbb{P}(U_m=a+2)}
         {\mathbb{P}(U_m=a)}
    =
    \frac{m-a}{m+a+2}
    \leq
    \exp\left(-\frac{2(a+1)}{m+1}\right).
\]
The last inequality follows from the standard inequality $\frac{1-x}{1+x}\leq e^{-2x}$ for $0\leq
x\leq 1$, with $x=(a+1)/(m+1)$. Applying this inequality repeatedly, starting from $a=0$
or $a=1$ depending on the parity of $m$, and using the symmetry of the distribution of $U_m$, we
obtain estimate \eqref{eq:one_dimensional_gaussian}.

Since the random variables $U_m$ and $W_m$ are independent, for any point
$x=(x_1,x_2)\in\mathbb{Z}^2$ we have
\[
    \mathbb{P}(S_m=x) = \mathbb{P}(U_m=x_1+x_2) \mathbb{P}(W_m=x_1-x_2) \leq \frac{C_3^2}{m} \exp\left( -c_2\frac{(x_1+x_2)^2+(x_1-x_2)^2}{m} \right).
\]
Noting that
\[
    (x_1+x_2)^2+(x_1-x_2)^2=2|x|^2,
\]
we obtain, with $C_1=C_3^2$ and $c_1=2c_2$,
\[
    \mathbb{P}(S_m=x)
    \leq \frac{C_1}{m}
    \exp\left(-c_1\frac{|x|^2}{m}\right).
\]

We use Hoeffding's inequality (see~\cite[Theorem~2, formula (2.6), p.~16]{hoeffding}). If
$X_1,\dots,X_m$ are independent random variables satisfying $a_i\leq X_i\leq b_i$ almost surely, and
$\overline X=\frac{1}{m}\sum_{i=1}^m X_i$, then for $u>0$ we have
\[
    \mathbb{P}(\overline X-\mathbb{E}\overline X\geq u)
    \leq \exp\left(-\frac{2m^2u^2}{\sum_{i=1}^{m}(b_i-a_i)^2}\right).
\]
In our case $U_m=\sum_{i=1}^{m}(U_i-U_{i-1})$, and the increments $X_i=U_i-U_{i-1}$ are independent,
take the values $-1$ and $1$ with equal probabilities, so $\mathbb{E}X_i=0$. Also,
$\overline X=U_m/m$. Applying Hoeffding's inequality with $a_i=-1$, $b_i=1$ and $u=R/m$, we obtain
for $R>0$
\[
    \mathbb{P}(U_m\geq R)\leq \exp\left(-\frac{2R^2}{4m}\right)
    =\exp\left(-\frac{R^2}{2m}\right).
\]
By symmetry of $U_m$, and since $U_m$ and $W_m$ have the same distribution, we have
\[
    \mathbb{P}(|U_m|>R)=\mathbb{P}(|W_m|>R)
    \leq 2\exp\left(-\frac{R^2}{2m}\right).
\]
Since $|S_m|^2=(U_m^2+W_m^2)/2$, the condition $|S_m|>R$ implies that at least one of
$|U_m|$, $|W_m|$ is greater than $R$. Therefore,
\[
    \mathbb{P}(|S_m|>R) \leq \mathbb{P}(|U_m|>R) + \mathbb{P}(|W_m|>R) \leq 4\exp\left(-\frac{R^2}{2m}\right).
\]
This proves inequality \eqref{eq:walk_tail}.

We now estimate the probability that the walk lies on a fixed line through lattice points at time $m$.

Let $d$ be a primitive vector and $v\in\mathbb{Z}^2$ an arbitrary lattice point. Then all lattice points on the line through $v$ in the direction of $d$ have the form
\[
    v+ld,\qquad l\in\mathbb{Z}.
\]
Thus, estimate \eqref{eq:two_dimensional_gaussian} yields
\[
    \mathbb{P}(S_m\in v+\mathbb{Z}d)
    \leq
    \frac{C_1}{m}
    \sum_{l\in\mathbb{Z}}
    \exp\left(-c_1\frac{|v+ld|^2}{m}\right).
\]

For some $a\geq 0$ and $b\in\mathbb{R}$ we have
\[
    |v+ld|^2=a^2+|d|^2(l-b)^2,
\]
where $a$ is the distance from the origin to the line. Therefore,
\[
    \mathbb{P}(S_m\in v+\mathbb{Z}d) \leq \frac{C_1}{m} \sum_{l\in\mathbb{Z}} \exp\left(-c_1\frac{|d|^2(l-b)^2}{m}\right) \leq \frac{C_2}{m} \left(1+\frac{\sqrt{m}}{|d|}\right).
\]
The last inequality follows from the standard estimate for a Gaussian sum over equally spaced points; the constant $C_2$ is independent of $m$, $v$ and $d$.

Thus, for any primitive vector $d$ and any $v\in\mathbb{Z}^2$ we obtain
\[
    \mathbb{P}(S_m\in v+\mathbb{Z}d)
    \leq C_2\left(
        \frac{1}{m}
        +
        \frac{1}{|d|\sqrt{m}}
    \right).
\]
\end{proof}

For a primitive vector $d=(d_1,d_2)$, consider the one-dimensional random walk with partial sums
\[
    Y_j^{(d)}=[d,S_j].
\]
As in the previous section, set
\[
    p_m(d)= \mathbb{P}(Y_1^{(d)}>0,\dots,Y_m^{(d)}>0),\qquad q_m(d)= \mathbb{P}(Y_1^{(d)}\geq 0,\dots,Y_m^{(d)}\geq 0),
\]
and set $p_0(d)=q_0(d)=1$.

\begin{lemma}\label{lem:halfplane_estimate}
For every primitive vector $d$ and every integer $m\geq 0$ we have the estimate
\begin{equation}
    q_m(d)\leq\frac{2e}{\sqrt{m+1}},
    \qquad m\geq 0.
    \label{eq:uniform_q}
\end{equation}
\end{lemma}

\begin{proof}
Define the generating functions
\[
    P_d(s)=\sum_{m=0}^{\infty}p_m(d)s^m,
    \qquad
    Q_d(s)=\sum_{m=0}^{\infty}q_m(d)s^m.
\]
Also set
\[
    h_m(d)=\mathbb{P}(Y_m^{(d)}=0)
\]
and
\[
    H_d(s)=\sum_{m=1}^{\infty}
    \frac{h_m(d)}{m}s^m.
\]

By the symmetry of the increment distribution of the one-dimensional random walk, we have
\[
    \mathbb{P}(Y_m^{(d)}>0) =\frac{1-h_m(d)}{2},\qquad \mathbb{P}(Y_m^{(d)}\geq 0) =\frac{1+h_m(d)}{2}.
\]
Using Sparre Andersen's formulas from the proof of Lemma~3, we obtain
\begin{equation}
    P_d(s)=
    \frac{\exp(-H_d(s)/2)}{\sqrt{1-s}},
    \qquad
    Q_d(s)=
    \frac{\exp(H_d(s)/2)}{\sqrt{1-s}},
    \quad |s|<1.
    \label{eq:projection_generating_functions}
\end{equation}

In~\cite{13} the asymptotic formula
\[
    p_m(d)\sim
    \frac{C_d}{\sqrt{\pi m}},
    \qquad m\to\infty,
\]
was proved, where
\begin{equation}
    C_d=
    \exp\left(
        \frac{1}{4\pi}
        \int_{-\pi}^{\pi}
        \ln\left(
            1-\frac{\cos d_1\theta+\cos d_2\theta}{2}
        \right)d\theta
    \right).
    \label{eq:projection_constant}
\end{equation}
Also,
\[
    C_d=\exp\left(-\frac{H_d(1)}{2}\right).
\]

We show that $C_d$ is bounded away from zero uniformly in the primitive vector $d$.

Without loss of generality, assume that $d_1\neq 0$. Then
\[
    1-\frac{\cos d_1\theta+\cos d_2\theta}{2}
    \geq
    \frac{1-\cos d_1\theta}{2}
    =
    \sin^2\frac{d_1\theta}{2}.
\]
Thus,
\[
    \ln C_d
    \geq
    \frac{1}{4\pi}
    \int_{-\pi}^{\pi}
    \ln\left(\sin^2\frac{d_1\theta}{2}\right)
    d\theta.
\]
Since $d_1$ is a nonzero integer,
\[
    \int_{-\pi}^{\pi}
    \ln\left(\sin^2\frac{d_1\theta}{2}\right)
    d\theta
    =-4\pi\ln 2.
\]
Thus,
\begin{equation}
    C_d\geq\frac12.
    \label{eq:projection_constant_lower}
\end{equation}

For $0<s<1$ we have $H_d(s)\leq H_d(1)$, and hence it follows from
\eqref{eq:projection_generating_functions} and \eqref{eq:projection_constant_lower} that
\[
    Q_d(s)
    \leq
    \frac{\exp(H_d(1)/2)}{\sqrt{1-s}}
    =
    \frac{1}{C_d\sqrt{1-s}}
    \leq
    \frac{2}{\sqrt{1-s}}.
\]

The probabilities $q_m(d)$ are nonincreasing: a longer walk must satisfy more half-plane conditions.
Thus, for $0<s<1$
\[
    Q_d(s) \geq \sum_{j=0}^{m}q_j(d)s^j \geq q_m(d)\sum_{j=0}^{m}s^j \geq (m+1)q_m(d)s^m.
\]
Thus,
\[
    q_m(d)\leq
    \frac{2}{(m+1)s^m\sqrt{1-s}}.
\]
Setting, for $m\geq 1$,
\[
    s=\frac{m}{m+1}
\]
and using
\[
    \left(\frac{m}{m+1}\right)^m\geq e^{-1},
\]
we get the desired uniform estimate
\[
    q_m(d)\leq\frac{2e}{\sqrt{m+1}},
    \qquad m\geq 0.
\]
For $m=0$ the inequality is immediate.
\end{proof}

For any primitive vector $d$, define the probabilities
\begin{equation}
    F_t(d)=
    \mathbb{P}\left(
        S_t\in(\mathbb{Z}\setminus\{0\})d,\,
        [d,S_j]\geq 0,\quad 0\leq j\leq t
    \right).
    \label{eq:F_t_definition}
\end{equation}
In other words, $F_t(d)$ is the probability that during its first $t$ steps the walk stays in the closed left half-plane of the line through the origin in direction $d$, and reaches the line at time $t$ at a point different from the origin.

\begin{lemma}\label{lem:contact_estimate}
For every primitive vector $d$ we have
\begin{equation}
    F_t(d)=0,\qquad t<|d|.
    \label{eq:F_t_zero}
\end{equation}
There exist positive constants $C_1,C_2$, independent of $d$ and $t$, such that
\begin{equation}
    F_t(d)\leq
    C_1\left(
        \frac{1}{t^2}
        +
        \frac{1}{|d|t^{3/2}}
    \right),
    \qquad t\geq 1.
    \label{eq:F_t_estimate}
\end{equation}
\begin{equation}
    \sum_{t=1}^{\infty}F_t(d)
    \leq\frac{C_2}{|d|}.
    \label{eq:F_t_sum}
\end{equation}
\end{lemma}

\begin{proof}
Each step has length one, and the nearest nonzero lattice point on the line is at distance $|d|$ from the origin. Thus,
\[
    F_t(d)=0,\qquad t<|d|.
\]

To estimate $F_t(d)$, divide the random walk of length $t$ into three parts. Set
\[
    t_1=\left\lfloor\frac{t}{3}\right\rfloor,
    \qquad t_2=t-2t_1.
\]
Thus, the lengths of the three parts are $t_1,t_2,t_1$.

Denote by $A,B,D$ the displacements over the three parts:
\[
    A=S_{t_1},\qquad B=S_{t-t_1}-S_{t_1},\qquad D=S_t-S_{t-t_1}.
\]
Clearly,
\[
    S_t=A+B+D,
\]
and the random variables $A,B,D$ are independent.

By the definition of $F_t(d)$, the following inequalities must hold in the first part:
\[
    [d,S_j]\geq 0,\qquad j=0,\dots,t_1.
\]
The probability that these inequalities hold is $q_{t_1}(d)$.

Now reverse the last part of the walk and measure its partial sums from the endpoint:
\[
    \widetilde S_j=S_{t-j}-S_t,
    \qquad j=0,\dots,t_1.
\]
Since $S_t$ lies on the line through the origin in the direction $d$, we have $[d,S_t]=0$.
Thus,
\[
    [d,\widetilde S_j]
    =
    [d,S_{t-j}-S_t]
    =
    [d,S_{t-j}]
    \geq 0.
\]
By the symmetry of the increment distribution, $\widetilde S_j$ are also partial sums of a simple
symmetric random walk. Hence the probability that these inequalities hold is also $q_{t_1}(d)$.

These conditions on the first and last parts depend on disjoint groups of increments and are therefore independent.

Now fix the increments of the first and last parts. This fixes the vectors
$A$ and $D$. Since the endpoint $S_t$ must lie on the line, we need
\[
    A+B+D\in\mathbb{Z}d,
\]
or, equivalently,
\[
    B\in-(A+D)+\mathbb{Z}d.
\]

We ignore all other restrictions on the partial sums of the middle part. Also, we drop the requirement $S_t\neq 0$. Dropping these conditions can only increase the probability.

Thus, by independence of the increments, we obtain
\[
    F_t(d)\leq
    q_{t_1}^2(d)
    \sup_{v\in\mathbb{Z}^2}
    \mathbb{P}(S_{t_2}\in v+\mathbb{Z}d).
\]
Denote by $C_3$ the constant in estimate \eqref{eq:line_probability}. Applying estimates
\eqref{eq:line_probability} and \eqref{eq:uniform_q} from Lemmas~\ref{lem:walk_estimates}
and~\ref{lem:halfplane_estimate}, we have, with $C_4=4e^2 C_3$,
\[
    F_t(d)\leq
    \frac{C_4}{t_1+1}
    \left(
        \frac{1}{t_2}
        +
        \frac{1}{|d|\sqrt{t_2}}
    \right).
\]
Since $t_1+1\geq t/3$ and $t_2\geq t/3$, we finally obtain, with $C_1=9C_4$,
\[
    F_t(d)\leq
    C_1\left(
        \frac{1}{t^2}
        +
        \frac{1}{|d|t^{3/2}}
    \right),
    \qquad t\geq 1.
\]

It follows from \eqref{eq:F_t_zero} and inequality \eqref{eq:F_t_estimate} that
\[
    \sum_{t=1}^{\infty}F_t(d) = \sum_{t\geq |d|}F_t(d) \leq C_1\sum_{t\geq |d|}\frac{1}{t^2} + \frac{C_1}{|d|} \sum_{t\geq |d|}\frac{1}{t^{3/2}} \leq C_5\left( \frac{1}{|d|} + \frac{1}{|d|^{3/2}} \right).
\]
We can take $C_5=3C_1$. Noting that $|d|\geq 1$, we obtain, with $C_2=2C_5$,
\[
    \sum_{t=1}^{\infty}F_t(d)
    \leq\frac{C_2}{|d|}.
\]
\end{proof}

Define the event $H_k$ by
\begin{equation}
    H_k=
    \left\{
    \begin{array}{l}
        S_k\neq 0;\\\relax
        [S_k,S_j]\geq 0,\quad 0\leq j\leq k;\\
        \exists s\in\{1,\dots,k-1\}:\ [S_k,S_s]=0,\quad S_s\notin\{0,S_k\}
    \end{array}
    \right\}.
    \label{eq:H_k}
\end{equation}

In other words, $H_k$ is the event that the endpoint $S_k$ is not the origin, all partial
sums $S_0,\dots,S_k$ lie in the closed left half-plane of the oriented line through the points $0$
and $S_k$ in the direction of $S_k$, and at least one intermediate partial sum $S_s$ lies
on this line but is neither the start nor the end of the path.
Note that the point $S_s$ need not lie on the segment joining $0$ and $S_k$.

\begin{lemma}\label{lem:no_shift_estimate}
For any $k\geq 2$ and any $R\geq 1$ we have the inequalities
\begin{equation}
    \mathbb{P}(S_k\neq 0,\ \kappa_k=0,\ |S_k|\leq R)
    \leq
    k\mathbb{P}(H_k,\ |S_k|\leq R),
    \label{eq:delta_H_k}
\end{equation}
and
\begin{equation}
    \mathbb{P}(H_k,\ |S_k|\leq R)
    \leq
    \sum_{\substack{
        d\text{ -- primitive}\\
        1\leq |d|\leq R
    }}
    \sum_{s=1}^{k-1}
    F_s(d)F_{k-s}(d).
    \label{eq:H_k_estimate}
\end{equation}
\end{lemma}

\begin{proof}
First we prove inequality \eqref{eq:delta_H_k}. Consider a random walk path of length $k$ with
\[
    S_k\neq 0,\qquad \kappa_k=0.
\]
Set $w=S_k$.

As in the proof of Lemma~2, extend the polygonal path $S_0,\dots,S_k$ to all integer indices by the rule
\[
    S_{j+k}=S_j+w.
\]
Consider the sequence
\[
    Y_j=[w,S_j]
\]
and denote by $T$ the set of times when it reaches its minimum:
\[
    T=\left\{
        j\in\mathbb{Z}:
        Y_j=\min_{0\leq i<k}Y_i
    \right\}.
\]

All the points $S_j$, $j\in T$, lie on the same line parallel to $w$. Fix some time
$t_0\in T$. Then for each $j\in T$ there is a real number $\lambda_j$ such that
\[
    S_j=S_{t_0}+\lambda_jw.
\]
It follows from $S_{j+k}=S_j+w$ that
\begin{equation}
    \lambda_{j+k}=\lambda_j+1,
    \qquad j\in T.
    \label{eq:lambda_periodicity}
\end{equation}

We show that if $\kappa_k=0$, then there are two times $t,j\in T$ such that $t<j<t+k$ and
\begin{equation}
    \lambda_j-\lambda_t\notin\{0,1\}.
    \label{eq:lambda_difference}
\end{equation}

Suppose instead that for every $t\in T$ and $j\in T\cap(t,t+k)$ we have
\[
    \lambda_j-\lambda_t\in\{0,1\}.
\]
Fix an arbitrary time $t\in T$. Then for all $j\in T\cap[t,t+k)$ the values $\lambda_j$ are either $\lambda_t$ or $\lambda_t+1$.

Also, they are nondecreasing in time. Indeed, for any $j_1,j_2\in T\cap[t,t+k)$ such
that $j_1<j_2$, by the assumption we have
\[
    \lambda_{j_2}-\lambda_{j_1}\in\{0,1\},
\]
and hence $\lambda_{j_2}\geq\lambda_{j_1}$.

There are two cases.

If all the values $\lambda_j$, $j\in T\cap[t,t+k)$, equal $\lambda_t$, then all the
corresponding contact points coincide with the point $S_t$. Thus, by criterion
\eqref{eq:admissible_shift} the cyclic permutation $\sigma_t$ is admissible.

Now suppose there is a time $j\in T\cap(t,t+k)$ for which $\lambda_j=\lambda_t+1$. Let $t'$ be the first such time:
\[
    t'=\min\left\{
        j\in T\cap(t,t+k):
        \lambda_j=\lambda_t+1
    \right\}.
\]

Since $\lambda_j$ is nondecreasing within this period, for all
$j\in T\cap[t',t+k)$ we have
\[
    \lambda_j=\lambda_t+1.
\]
By the choice of $t'$, for all $j\in T\cap[t,t')$ we have
$\lambda_j=\lambda_t$. Thus, by equation \eqref{eq:lambda_periodicity},
\[
    \lambda_{j+k}=\lambda_t+1.
\]
Thus, for all contact times $j\in T\cap[t',t'+k)$ we have
\[
    \lambda_j=\lambda_t+1=\lambda_{t'}.
\]
Hence all the corresponding contact points coincide with the point $S_{t'}$.

The cyclic permutation $\sigma_{t'}$ is therefore admissible.

In both cases there is an admissible cyclic permutation, contrary to
$\kappa_k=0$. This proves that there are times $t,j$ satisfying condition
\eqref{eq:lambda_difference}.

Consider the cyclic permutation $\sigma_t$ for the time $t$ found above. The partial sums after this permutation are
\[
    S_i(\sigma_t)=S_{t+i}-S_t,
    \qquad i=0,\dots,k.
\]
Since $t\in T$, all these partial sums lie in the closed left half-plane of the line through the
points $S_0(\sigma_t)=0$ and $S_k(\sigma_t)=w$.

At time $s=j-t$ we have
\[
    S_s(\sigma_t)
    =
    S_j-S_t
    =
    (\lambda_j-\lambda_t)w.
\]
Thus, the point $S_s(\sigma_t)$ lies on the line, but by
\eqref{eq:lambda_difference} it is neither the start nor the end of the shifted path.

Thus, if $S_k\neq 0$ and $\kappa_k=0$, there is a cyclic permutation such that the entire
polygonal path lies in a closed half-plane determined by the line through its starting point and
endpoint, and at least one intermediate contact with this line occurs at a point different from both
endpoints of the path.

Denote by $H_k^{(t)}$ the event that condition \eqref{eq:H_k} holds after applying the cyclic
permutation $\sigma_t$.

The argument above gives the inclusion
\[
    \{S_k\neq 0,\ \kappa_k=0\}
    \subseteq
    \bigcup_{t=0}^{k-1}H_k^{(t)}.
\]
Therefore, for any $R\geq 1$,
\[
    \mathbb{P}(S_k\neq 0,\ \kappa_k=0,\ |S_k|\leq R) \leq \sum_{t=0}^{k-1} \mathbb{P}(H_k^{(t)},\ |S_k|\leq R).
\]

Since a cyclic permutation of the increments does not change the distribution of the walk or its endpoint $S_k$, we have
\[
    \mathbb{P}(H_k^{(t)},\ |S_k|\leq R)
    =
    \mathbb{P}(H_k,\ |S_k|\leq R).
\]
Thus,
\[
    \mathbb{P}(S_k\neq 0,\ \kappa_k=0,\ |S_k|\leq R)
    \leq
    k\mathbb{P}(H_k,\ |S_k|\leq R).
\]

We now prove inequality \eqref{eq:H_k_estimate} by estimating the probability of
$H_k\cap\{|S_k|\leq R\}$.

Let $d=d(S_k)$ be the primitive vector in the same direction as the vector $S_k$, and let
$s$ be a time when the path touches the supporting line at a point other than its start or end.

Since the point $S_s$ lies on the line through the origin in the direction $d$, and $S_s\neq 0$, we
have
\[
    S_s\in(\mathbb{Z}\setminus\{0\})d.
\]
Similarly, the condition $S_s\neq S_k$ implies that
\[
    S_k-S_s\in(\mathbb{Z}\setminus\{0\})d.
\]

Divide the random walk into two parts: $S_0,\dots,S_s$ and $S_s,\dots,S_k$. By the definition of the
event $H_k$, both parts lie in the same closed half-plane.

Furthermore, since $[d,S_s]=0$, for the second part we have
\[
    [d,S_{s+j}-S_s]=[d,S_{s+j}]\geq 0,
    \qquad j=0,\dots,k-s.
\]

Thus, the first part satisfies the conditions defining $F_s(d)$, while the second part, after translating its starting point to the origin,
satisfies the conditions defining $F_{k-s}(d)$.

For fixed $d$ and $s$, these conditions depend on disjoint groups of increments and are therefore
independent.

Also, the condition $|S_k|\leq R$ implies $|d|\leq R$.

Thus, summing over all possible primitive vectors $d$ and intermediate contact times $s$, we
obtain
\[
    \mathbb{P}(H_k,\ |S_k|\leq R)
    \leq
    \sum_{\substack{
        d\text{ -- primitive}\\
        1\leq |d|\leq R
    }}
    \sum_{s=1}^{k-1}
    F_s(d)F_{k-s}(d).
\]
\end{proof}

\begin{lemma}
\label{lem:delta_estimate}
There is an absolute constant $C_1>0$ such that for every $k\geq 2$ we have
\begin{equation}
    \delta_k\leq C_1\frac{\ln k}{\sqrt{k}}.
    \label{eq:delta_estimate}
\end{equation}
\end{lemma}

\begin{proof}
We use Lemmas~\ref{lem:walk_estimates}--\ref{lem:no_shift_estimate}. First, estimate the inner sum on the right-hand side of \eqref{eq:H_k_estimate}.

By symmetry of the sum under the exchange of $s$ and $k-s$, we have
\[
    \sum_{s=1}^{k-1}F_s(d)F_{k-s}(d)
    \leq
    2\sum_{s=1}^{\lfloor k/2\rfloor}
    F_s(d)F_{k-s}(d).
\]
Since for $s\leq k/2$ we have $k-s\geq k/2$, estimate \eqref{eq:F_t_estimate} with the constant written here as $C_2$ yields, with $C_3=4C_2$,
\[
    F_{k-s}(d) \leq C_2\left( \frac{1}{(k-s)^2} + \frac{1}{|d|(k-s)^{3/2}} \right) \leq C_3\left( \frac{1}{k^2} + \frac{1}{|d|k^{3/2}} \right).
\]
Thus,
\[
    \sum_{s=1}^{k-1}F_s(d)F_{k-s}(d) \leq 2C_3\left( \frac{1}{k^2} + \frac{1}{|d|k^{3/2}} \right) \sum_{s=1}^{\lfloor k/2\rfloor}F_s(d).
\]
Applying estimate \eqref{eq:F_t_sum} with constant $C_4$, we obtain, with $C_5=2C_3C_4$,
\begin{equation}
    \sum_{s=1}^{k-1}F_s(d)F_{k-s}(d)
    \leq
    C_5\left(
        \frac{1}{|d|k^2}
        +
        \frac{1}{|d|^2k^{3/2}}
    \right).
    \label{eq:F_convolution}
\end{equation}

Substituting this estimate into inequality \eqref{eq:H_k_estimate}, we obtain
\[
    \mathbb{P}(H_k,\ |S_k|\leq R) \leq \frac{C_5}{k^2} \sum_{\substack{ d\text{ -- primitive}\\ 1\leq |d|\leq R }} \frac{1}{|d|} + \frac{C_5}{k^{3/2}} \sum_{\substack{ d\text{ -- primitive}\\ 1\leq |d|\leq R }} \frac{1}{|d|^2}.
\]

To estimate these sums, we sum over all nonzero vectors of the lattice $\mathbb{Z}^2$, rather than
only primitive vectors. This can only increase both sums.

The number of points of $\mathbb{Z}^2$ in the annulus
\[
    r\leq |d|<r+1,
\]
is $O(r+1)$. Thus, there exist constants $C_6$ and $C_7$ such that for any
$R\geq 1$
\[
    \sum_{\substack{d\in\mathbb{Z}^2\\
                    1\leq |d|\leq R}}
    \frac{1}{|d|}
    \leq C_6R,
\]
and
\[
    \sum_{\substack{d\in\mathbb{Z}^2\\
                    1\leq |d|\leq R}}
    \frac{1}{|d|^2}
    \leq C_7\ln(2R).
\]
Thus, with $C_8=C_5\max\{C_6,C_7\}$, we have
\begin{equation}
    \mathbb{P}(H_k,\ |S_k|\leq R)
    \leq
    C_8\left(
        \frac{R}{k^2}
        +
        \frac{\ln(2R)}{k^{3/2}}
    \right).
    \label{eq:H_k_final_estimate}
\end{equation}

Now return to $\delta_k$. When $S_k=0$, we have $\kappa_k=0$ by definition. Thus,
\[
    \delta_k=
    \mathbb{P}(\kappa_k=0)
    =
    \mathbb{P}(S_k=0)
    +
    \mathbb{P}(S_k\neq 0,\ \kappa_k=0).
\]
For any $R\geq 1$ this implies that
\[
    \delta_k \leq \mathbb{P}(S_k=0) + \mathbb{P}(|S_k|>R) + \mathbb{P}(S_k\neq 0,\ \kappa_k=0,\ |S_k|\leq R).
\]
Applying inequalities \eqref{eq:delta_H_k} and \eqref{eq:H_k_final_estimate}, we obtain
\begin{equation}
    \delta_k\leq
    \mathbb{P}(S_k=0)
    +
    \mathbb{P}(|S_k|>R)
    +
    C_8\left(
        \frac{R}{k}
        +
        \frac{\ln(2R)}{\sqrt{k}}
    \right).
    \label{eq:delta_R_estimate}
\end{equation}

Now set
\[
    R=\sqrt{4k\ln k}.
\]
Estimate \eqref{eq:two_dimensional_gaussian} implies that for some constant $C_9>0$
\[
    \mathbb{P}(S_k=0)\leq\frac{C_9}{k}.
\]
Also, by inequality \eqref{eq:walk_tail} we have
\[
    \mathbb{P}(|S_k|>R)
    \leq
    4\exp\left(-\frac{R^2}{2k}\right)
    =
    \frac{4}{k^2}.
\]
Finally,
\[
    \frac{R}{k}
    =
    2\sqrt{\frac{\ln k}{k}},
\]
and
\[
    \frac{\ln(2R)}{\sqrt{k}}
    =
    O\left(\frac{\ln k}{\sqrt{k}}\right).
\]
Substituting these estimates into \eqref{eq:delta_R_estimate}, we conclude that
there exists a constant $C_1>0$ such that
\[
    \delta_k\leq
    C_1\frac{\ln k}{\sqrt{k}},
    \qquad k\geq 2,
\]
as required.
\end{proof}

We now prove the main theorem.

\begin{proof}[Proof of Theorem~\ref{thm:vertices_asymptotics}]
The previous section gives
\[
    \mathbb{E}V_n
    =
    2\sum_{k=1}^{n}\frac{1}{k}
    -
    2\sum_{k=1}^{n}\frac{\delta_k}{k}.
\]
By Lemma~\ref{lem:delta_estimate} we have
\[
    \frac{\delta_k}{k}
    \leq C\frac{\ln k}{k^{3/2}},
    \qquad k\geq 2.
\]
Since the series
\[
    \sum_{k=2}^{\infty}\frac{\ln k}{k^{3/2}}
\]
converges, so does the series
\[
    \sum_{k=1}^{\infty}\frac{\delta_k}{k}.
\]
Thus, the expected number of edges of the convex hull can be written as
\[
    \mathbb{E}V_n = 2\sum_{k=1}^{n}\frac{1}{k} - 2\sum_{k=1}^{\infty}\frac{\delta_k}{k} + 2\sum_{k=n+1}^{\infty}\frac{\delta_k}{k}.
\]

We use the standard asymptotic formula for harmonic sums:
\[
    \sum_{k=1}^{n}\frac{1}{k}
    =
    \ln n+\gamma+O\left(\frac{1}{n}\right).
\]
Also, applying Lemma~\ref{lem:delta_estimate}, we obtain
\[
    \sum_{k=n+1}^{\infty}\frac{\delta_k}{k}
    \leq C\sum_{k=n+1}^{\infty}\frac{\ln k}{k^{3/2}}
    =O\left(\frac{\ln n}{\sqrt{n}}\right).
\]
Finally, we obtain
\[
    \mathbb{E}V_n
    =
    2\ln n+2\gamma
    -
    2\sum_{k=1}^{\infty}\frac{\delta_k}{k}
    +
    O\left(\frac{\ln n}{\sqrt{n}}\right).
\]
Setting
\[
    c_0=
    2\gamma-
    2\sum_{k=1}^{\infty}\frac{\delta_k}{k},
\]
we obtain the desired asymptotic formula \eqref{eq:vertices_asymptotics}.
\end{proof}

\section{Conclusion}

In this paper, we generalized the cyclic permutation lemma and obtained an exact formula for the expected number of edges of the convex hull of a planar random walk without the general position assumption. Applying these results to the simple symmetric random walk on the two-dimensional lattice, we showed that the leading asymptotic term remains unchanged. A natural question is whether these results can be extended to random walks in higher dimensions.

\end{document}